\documentclass[hidelinks,nohypdvips]{siamart251216}

\usepackage{amsfonts,amssymb}
\usepackage{physics}
\usepackage{booktabs}
\usepackage{bm}
\usepackage[noadjust]{cite}

\newsiamremark{remark}{Remark}
\newcommand{\intfa}[1]{\left\langle #1\right\rangle_{\partial I_n}}

\headers{Turbo post-processing of Galerkin solutions}{Issei Oikawa and Ken Toyoshima}
\title{Turbo post-processing of continuous Galerkin solutions
for ordinary differential equations\thanks{\funding{This work was supported by JSPS KAKENHI Grant Number JP22K03432.}}}
\author{Issei Oikawa\thanks{Department of Mathematics, Institute of Pure and Applied Sciences,
University of Tsukuba, 1-1-1 Tennodai, Tsukuba, Ibaraki, Japan (\email{ioikawa00@gmail.com}).}
\and Ken Toyoshima\thanks{Master's Program in Mathematics, Degree Programs in Pure and Applied Sciences,
Graduate School of Science and Technology, University of Tsukuba,
1-1-1 Tennodai, Tsukuba, Ibaraki, Japan (\email{toyoshima4466@gmail.com}).}}

\begin{document}
\maketitle

\begin{abstract}
We propose and analyze a turbo post-processing scheme for the continuous Galerkin (CG) method for the initial value problem of an ordinary differential equation $u'=f(t,u)$.
Starting from the CG solution of degree $k+1$, we add in each step appropriate Radau polynomials computed from the derivatives of $f$ and of the previous approximation.
We prove that the $\ell$-th post-processed solution is of class $C^\ell$ and converges with order $k+\ell+2$, so that after $k$ steps we obtain a piecewise polynomial approximation of class $C^k$ converging with order $2k+2$.
This final approximation coincides with the Hermite interpolant computed from $f$ and the nodal values of the CG solution.
A key ingredient is a superconvergence estimate for the $L^2$-orthogonal projection of the CG error.
Numerical results confirm the theoretical orders of convergence.
\end{abstract}



\section{Introduction}
We consider the initial value problem
 for an ordinary differential equation (ODE):
\begin{subequations} \label{ode}
\begin{align}
    \frac{du}{dt}(t)&= f(t, u(t)) \quad \text{for } t \in I := (0,T), \label{ode-a}
    \\
    u(0) &= u_0, \label{ode-b}
\end{align}
\end{subequations}
where $T>0$, $f(t,x)$ is a given function that is Lipschitz continuous with respect to $x$,
and $u_0$ is a given initial value.
The continuous Galerkin (CG) method for this problem was proposed and analyzed by Hulme \cite{Hulme1972a, Hulme1972b}.
In \cite{Hulme1972a}, 
it was shown that the CG solution of degree $k+1$, computed with Gauss--Legendre quadrature, converges with order $k+2$ on the whole interval and with order $2k+2$ at the nodes.
In \cite{Hulme1972b}, these results were extended to discrete CG methods in which the integrals are evaluated by general interpolatory quadrature formulas, and these methods were shown to be equivalent to one-step collocation methods and to interpolatory quadrature methods.
The discontinuous Galerkin (DG) method for ODEs goes back to Lesaint and Raviart \cite{LeRa1974}.
Delfour et al.\ \cite{DeHaTr1981} analyzed a class of DG methods that generalizes the method of \cite{LeRa1974}.
For linear equations, they proved that the DG solution of degree $k$ converges with order $k+1$ 
on the whole interval and with order $2k+1$ at the nodes.

Baccouch \cite{Baccouch2016} discovered that adding a specific Radau polynomial of degree $k+1$
 to the DG solution of degree $k$ yields an approximation that converges with order $k+2$, which is one order higher than that of the DG solution. This property can be  exploited to post-process the DG solution.
Zhang and Yi \cite{ZhaYi2023} extended this post-processing to the CG method: they added to the CG solution of degree $k+1$ a multiple of the Lobatto polynomial of degree $k+2$, with the coefficient computed from the CG solution, and proved that the resulting approximation converges with order $k+3$, which is one order higher than that of the CG solution.
Cockburn \cite{Cockburn2025} showed that
 the post-processing of the DG solution by Radau polynomials results in the same discretization as the CG method.
Cockburn and Lal \cite{CoLal2025} proposed the turbo post-processing (TPP) scheme
for the one-dimensional linear transport equation.
The TPP scheme is an iterative post-processing technique that
enhances the accuracy of the initial approximation
by augmenting it with appropriate Radau polynomials.
Each TPP step raises the polynomial degree and makes the approximation smoother, and the final approximation converges with order $2k+1$. Since each step is a simple elementwise computation that can be carried out in parallel, the TPP scheme requires much less computational time than computing the initial approximation.

In this paper, we propose and analyze a TPP scheme for the ODE problem. Our scheme starts from the CG solution of degree $k+1$, which converges with order $k+2$. In the first step, we add to it Radau polynomials of degree $k+2$ on each subinterval, with coefficients computed from the nodal values of $f$ and of the derivative of the CG solution. 
The resulting approximation is of class $C^1$ and converges with order $k+3$. 
The subsequent steps proceed in a similar way: in the $\ell$-th step, we add Radau polynomials of degree $k+\ell+1$ with coefficients involving the derivatives of $f$ and of the previous approximation, and obtain a piecewise polynomial of class $C^\ell$ that converges with order $k+\ell+2$. 
Thus, each step raises both the smoothness and the order of convergence by one, and after the final step ($\ell = k$), we obtain an approximation of class $C^k$ that converges with order $2k+2$.
The increase in the order of convergence by one in each step rests on two superconvergence properties of the CG solution. The first is the nodal superconvergence of order $2k+2$ \cite{Hulme1972a,ZhaYi2023}. The second, which we prove in this paper (Theorem~\ref{sc-pm}), is that the $L^2$-orthogonal projection of the error onto the space of piecewise polynomials of degree $m$ is of order $2k+2-m$ for $0\le m\le k$.

We mention some work related to our post-processing scheme.
For linear two-point boundary value problems, Pruess \cite{Pruess1986} proposed a piecewise Hermite interpolant of degree $2k+1$
that is constructed only from the nodal values of the collocation solution and the differential equation.
The idea of Pruess can also be applied to nonlinear initial value problems, and the resulting interpolant coincides with the final approximation of our TPP scheme.
For initial value problems, Zennaro \cite{Zennaro1985} proposed an iterative post-processing scheme based on defect correction for the collocation method,
in which each step raises both the polynomial degree and the order of convergence by one, as in our scheme.
Zennaro's scheme uses only the values of $f$ and yields continuous piecewise polynomials, whereas our TPP approximations are constructed using the derivatives of $f$ and are smoother.
Thus, the two schemes yield different approximations in general.

The rest of the paper is organized as follows. In Section~\ref{sect-cg}, we recall the CG method
and its superconvergence properties, and prove Theorem~\ref{sc-pm}. In Section~\ref{sect-tpp}, we introduce the Radau polynomials
and define the TPP scheme, and remark on the relation of the final approximation to Hermite interpolation. Section~\ref{sect-err} is devoted to the error analysis.
In Section~\ref{sect-num}, numerical results are presented to verify our error estimates.

\clearpage
\section{The continuous Galerkin method}\label{sect-cg}
\subsection{Notation}

The interval $I$ is partitioned into $N$ subintervals 
$I_n = [t_{n-1}, t_n]$, $1 \le n \le N$, with $0 = t_0 <t_1 <\cdots < t_N = T$.
Let  $h_n = t_n - t_{n-1}$  and $h=\max_{1 \le n \le N} h_n$.
 Let $\mathcal{I}_h$ denote this partition. We
assume that $\{\mathcal{I}_h\}_h$ is quasi-uniform, i.e., there exists
$\gamma>0$ independent of $h$ such that $h_n\ge\gamma h$ for $1\le n\le N$.
Note that $N\le T/(\gamma h)$, since $T=\sum_{n=1}^N h_n\ge\gamma Nh$.

For a function $w(t)$ possibly discontinuous at the nodes $\{t_n\}_{1\le n \le N-1}$,
the one-sided traces are denoted by
\[
w(t_n^\pm) = \lim_{\epsilon \to 0^+} w(t_n \pm \epsilon).
\]
Let $P_k(I_n)$ denote the space of polynomials of degree  $k$
on $I_n$, and set $P_{-1}(I_n) = \{0\}$.
The space of piecewise polynomials of degree $k \ge 0$ is defined by
\[
P_k(\mathcal{I}_h) = \{ q \in L^2(I) \mid q |_{I_n} \in P_k(I_n), 1 \le n \le N\}.
\]
We use the standard notation for the Sobolev spaces $H^m(J)$ and $W^{m,\infty}(J)$ on an interval $J$ (see, e.g.,~\cite{sobolevspaces}). 
The norm and seminorm of $H^m(J)$ are denoted by $\|w\|_{m,J}$ and $|w|_{m,J}$, respectively, and the norm of $W^{m,\infty}(J)$ by $\|w\|_{m,\infty,J}$.
Let $D^m w$ denote the  $m$-th derivative of $w$ with respect to $t$, with $D^0w = w$.
The $L^2$-inner product on $I_n$ and the boundary term on $\partial I_n$ are defined by
\[
(w,v)_{I_n} = \int_{I_n} w(t)v(t)\,dt,
\quad
\langle w, v\rangle_{\partial I_n} =
w(t_n^-)v(t_n^-) - w(t_{n-1}^+)v(t_{n-1}^+).
\]
Throughout this paper, the symbol $C$ denotes a generic constant independent of $h$.

\subsection{The CG method}
We recall the definition of the CG method for \eqref{ode}.
Let $k\ge 0$ be an integer.
The CG solution $u_{\rm CG} \in P_{k+1}(\mathcal{I}_h) \cap C(\overline{I})$ is defined by
\begin{align} \label{eq-cg-gen}
(Du_{\rm CG}, v_h )_{I_n}
  &= \qty(f(t, u_{\rm CG}(t)) , v_h)_{I_n}
  \quad \forall v_h \in P_k(I_n),  \quad 1 \le n \le N, \\
  u_{\rm CG}(0) &= u_0.
\end{align}
The earliest error estimates were established by Hulme \cite{Hulme1972a}
under the assumption $f\in C^{2k+2}(\overline{I}\times\mathbb{R})$.
Here we adopt the results from \cite{ZhaYi2023}, which hold under simpler hypotheses and require less regularity.

\begin{lemma}[{\cite[Lemma 2.5]{ZhaYi2023}}]\label{est-ucg}
Let $u \in H^{k+2}(I)$ be the exact solution of \eqref{ode} and
let $u_{\rm CG}$ be the CG solution of degree $k+1$.
Assume that $f_x(t,u(t)) \in C^k(\overline{I})$
and that $f_{xx}$ is bounded on $\overline{I} \times \mathbb{R}$.
Then there exist constants $C$ and $h_0$ such that, for $h\le h_0$,
\begin{align*}
    \|u - u_{\rm CG}\|_{0,I} \le C h^{k+2} \|u\|_{k+2, I}.
\end{align*}
Moreover, there exists a constant $C$ such that, for $h\le h_0$,
\begin{align} \label{sc}
  |u(t_n) - u_{\rm CG}(t_n)| \le C h^{2(k+1)} \|u\|_{k+2,I}, \quad 0 \le n \le N.
\end{align}
\end{lemma}
\subsection{Superconvergence of the projected error}\label{sect-sc-proj-err}
Let $m$ be an integer with $0 \le m \le k$ and let  $\mathsf{P}_m$ denote the $L^2$-orthogonal projection onto $P_m(\mathcal{I}_h)$.
The following theorem shows that the projected error $\mathsf{P}_m(u - u_{\rm CG})$
is also superconvergent. This result is essential for the error analysis of
the post-processed solutions.

\begin{theorem} \label{sc-pm}
Let $u \in H^{k+2}(I)$ be the exact solution of \eqref{ode} and let $f \in C^{k+1}(\overline{I}\times\mathbb{R})$. 
Assume that $f_{xx}$ is bounded on $\overline{I}\times\mathbb{R}$. Then there exist constants $C$ and $h_0$ such that,
for $0 \le m \le k$ and $h \le h_0$,
\begin{align*}
    \|\mathsf{P}_m (u - u_{\rm CG})\|_{0,I}
    \le Ch^{2(k+1)-m}\|u\|_{k+2,I}.
\end{align*}
\end{theorem}

In the rest of this section, we assume the hypotheses of Theorem~\ref{sc-pm}, and we write
$e=u-u_{\rm CG}$.
We define
\[
 M(t) = \int_0^1 f_x \qty(t, su(t) + (1-s)u_{\rm CG}(t))\,ds.
\]
Then it follows that
\begin{align}\label{eq-M}
f(t,u(t)) - f(t,u_{\rm CG}(t)) =  M(t) e(t).
\end{align}
By \eqref{ode-a}, \eqref{eq-M}, and \eqref{eq-cg-gen}, we have the Galerkin orthogonality
\begin{align}\label{cg-orth}
(De-Me,v_h)_{I_n}=(f(t,u_{\rm CG}(t))-Du_{\rm CG},v_h)_{I_n}=0\quad\forall v_h\in P_k(I_n),\ 1\le n\le N.
\end{align}
By \eqref{cg-orth}, we have $\mathsf P_k(De)=\mathsf P_k(Me)$. Since $Du_{\rm CG}\in P_k(I_n)$,
we also have $De-\mathsf P_k(De)=Du-\mathsf P_k(Du)$. Hence,
\begin{align}\label{eq-De}
De&=Du-\mathsf P_k(Du)+\mathsf P_k(Me)\quad\text{on }I_n,\ 1\le n\le N.
\end{align}

\begin{lemma}\label{lem-cg-local}
There exist constants $C$ and $h_0$ such that, for $h\le h_0$ and $1\le n\le N$, 
\[
\|D^ju_{\rm CG}\|_{\infty,I_n}\le C,\quad 0\le j\le k.
\]
Consequently, we have
\[
\|D^iM\|_{\infty,I_n}\le C,\quad 0\le i\le k.
\]
\end{lemma}
\begin{proof}
Let $\mathsf P_{k+1}$ denote the $L^2$-orthogonal projection onto $P_{k+1}(\mathcal{I}_h)$,
and set $\theta_h=\mathsf P_{k+1}u-u_{\rm CG}\in P_{k+1}(\mathcal{I}_h)$.
By Lemma~\ref{est-ucg} and the approximation property of $\mathsf P_{k+1}$,
\[
 \|\theta_h\|_{0,I}\le\|u-\mathsf P_{k+1}u\|_{0,I} + \|e\|_{0,I} \le Ch^{k+2}\|u\|_{k+2,I}.
\]
The inverse inequality gives 
\begin{align*} 
\|D^j\theta_h\|_{\infty,I_n}
&\le Ch^{-j-1/2}\|\theta_h\|_{0,I_n}
\le Ch^{k-j+3/2}\|u\|_{k+2,I}\le C 
\end{align*}
for $0\le j\le k$. Moreover, since
$D^j\mathsf P_{k+1}u = D^ju - D^j(u-\mathsf P_{k+1}u)$, we have
\begin{align*}
\|D^j\mathsf P_{k+1}u\|_{\infty,I_n}
&\le \|D^ju\|_{\infty,I_n}+\|D^j(u-\mathsf P_{k+1}u)\|_{\infty,I_n}\\
&\le C\|u\|_{k+2,I}+Ch^{k-j+3/2}|u|_{k+2,I_n}
\le C\|u\|_{k+2,I},
\end{align*}
where we have used the embedding $H^{k+2}(I)\subset C^{k+1}(\overline{I})$ for the first term
and a standard scaling argument for the second.
Since $u_{\rm CG}=\mathsf P_{k+1}u-\theta_h$, the first assertion follows. The bounds on $M$ follow from the chain rule,
since $D^iM$ involves the derivatives of $f_x$ of order at most $i$.
\end{proof}
The following lemma is the key to the proof of Theorem~\ref{sc-pm}.

\begin{lemma} \label{lemm-elm}
Let $m$ be an integer with $0 \le m \le k$.
Then there exist constants $C$ and $h_0$ such that, for $h\le h_0$ and $1\le n\le N$,
\begin{align}\label{eq-ev-claim}
|(e,v)_{I_n}|\le C\qty(h^{k-m}\|e\|_{0,I_n}+h^{1/2}|e(t_n)|)\|v\|_{0,I_n}\quad\forall v\in P_m(I_n).
\end{align}
\end{lemma}
\begin{proof}
We use induction on $m$ downward from $m=k$. For $m=k$, \eqref{eq-ev-claim} follows from the Cauchy--Schwarz inequality.
Let $0\le m\le k-1$, suppose that \eqref{eq-ev-claim} holds for $m+1,\dots,k$ in place of $m$,
and let $v\in P_m(I_n)$. Set 
\[ w(t)=\int_{t_{n-1}}^tv(s)\,ds.
\]
By the Cauchy--Schwarz inequality, we have
\[
\|w\|_{0,I_n}\le h^{1/2}\|w\|_{\infty,I_n}\le h\|v\|_{0,I_n}.
\]
Taking $v_h=w \in P_{m+1}(I_n) \subset  P_{k}(I_n)$ in \eqref{cg-orth} and integrating by parts, we have
\begin{align*}
(Me,w)_{I_n}=(De,w)_{I_n}=e(t_n)w(t_n) - e(t_{n-1})w(t_{n-1})-(e,Dw)_{I_n}.
\end{align*}
Since $w(t_{n-1})=0$ and $Dw=v$, we obtain
\begin{align*}
(e,v)_{I_n}=e(t_n)w(t_n)-(Me,w)_{I_n}.
\end{align*}
The first term is bounded by
\[
|e(t_n)w(t_n)|\le h^{1/2}|e(t_n)|\|v\|_{0,I_n}.
\]
By Taylor's theorem, we have
\begin{align}\label{eq-M-taylor}
M(t)=\sum_{p=0}^{k-m-2}\frac{1}{p!}D^pM(t_{n-1})(t-t_{n-1})^p+R(t)(t-t_{n-1})^{k-m-1},
\end{align}
where, with $q=k-m-1$, the remainder is given by
\[
R(t)=\frac{1}{(q-1)!}\int_0^1(1-s)^{q-1}D^qM\bigl(t_{n-1}+s(t-t_{n-1})\bigr)\,ds.
\]
For $m=k-1$ (i.e., $q=0$), the sum in \eqref{eq-M-taylor} is empty and we simply set $R=M$. It satisfies
\[
\|R\|_{\infty,I_n}\le\|D^{k-m-1}M\|_{\infty,I_n}.
\]
Hence, by Lemma~\ref{lem-cg-local},
\[
 \|D^pM\|_{\infty,I_n}+\|R\|_{\infty,I_n}\le C,\quad 0\le p\le k-m-2.
\]
Substituting \eqref{eq-M-taylor} into $(Me,w)_{I_n}$, we have
\begin{align*}
(Me,w)_{I_n}
=\sum_{p=0}^{q-1}\frac{1}{p!}D^pM(t_{n-1})\bigl(e,(t-t_{n-1})^pw\bigr)_{I_n}
+\bigl(Re,(t-t_{n-1})^{q}w\bigr)_{I_n}.
\end{align*}
For $0\le p\le q-1$, we have $(t-t_{n-1})^pw\in P_{m+1+p}(I_n)$ with $m+1\le m+1+p\le k$ and
\[
\|(t-t_{n-1})^pw\|_{0,I_n}\le h^{p+1}\|v\|_{0,I_n},
\]
so that the inductive hypothesis gives
\begin{align*}
\bigl|\bigl(e,(t-t_{n-1})^pw\bigr)_{I_n}\bigr|
&\le C\qty(h^{k-m-1-p}\|e\|_{0,I_n}+h^{1/2}|e(t_n)|)h^{p+1}\|v\|_{0,I_n}\\
&\le C\qty(h^{k-m}\|e\|_{0,I_n}+h^{1/2}|e(t_n)|)\|v\|_{0,I_n}.
\end{align*}
For the term containing $R$, the Cauchy--Schwarz inequality gives
\begin{align*}
\bigl|\bigl(Re,(t-t_{n-1})^{q}w\bigr)_{I_n}\bigr|
&\le\|R\|_{\infty,I_n}h^{q}\|e\|_{0,I_n}\|w\|_{0,I_n} \\
&\le Ch^{k-m}\|e\|_{0,I_n}\|v\|_{0,I_n}.
\end{align*}
Therefore, we obtain
\[
|(Me,w)_{I_n}|\le C\qty(h^{k-m}\|e\|_{0,I_n}+h^{1/2}|e(t_n)|)\|v\|_{0,I_n}.
\]
Together with the bound on the first term, this yields \eqref{eq-ev-claim} for $m$,
which completes the proof.
\end{proof}

\begin{proof}[Proof of Theorem~\ref{sc-pm}]
Taking $v=\mathsf P_me$ in Lemma~\ref{lemm-elm} and noting that
\[ 
(e,\mathsf P_me)_{I_n}=\|\mathsf P_me\|_{0,I_n}^2,
\] 
we have
\[
\|\mathsf P_me\|_{0,I_n}\le C\qty(h^{k-m}\|e\|_{0,I_n}+h^{1/2}|e(t_n)|),\quad 1\le n\le N.
\]
Squaring, summing over $n$, and using $N\le T/(\gamma h)$, we obtain
\[
\|\mathsf P_me\|_{0,I}\le C\qty(h^{k-m}\|e\|_{0,I}+\max_{1\le n\le N}|e(t_n)|).
\]
The assertion follows from Lemma~\ref{est-ucg}.
\end{proof}

\section{Turbo post-processing}\label{sect-tpp}
\subsection{Radau polynomials}
We introduce the Radau polynomials to
define our turbo post-processing.
Let $\widetilde{L}_{m}$ denote the Legendre polynomial of degree $m$ on $[-1,1]$
normalized so that $\widetilde{L}_{m}(1) = 1$ and $\widetilde{L}_{m}(-1) = (-1)^m$.
The right and left Radau polynomials on $[-1,1]$ are defined, respectively, by
\begin{align*}
    \widetilde{R}_+(t) &=
    \frac{1}{2}((-1)^{k}\widetilde{L}_{k} (t)+ (-1)^{k+1}\widetilde{L}_{k+1}(t)), \\
    \widetilde{R}_-(t) &= \frac{1}{2}(\widetilde{L}_{k} (t)+ \widetilde{L}_{k+1}(t)).
\end{align*}
The right and left Radau polynomials $R_{\pm,n}$ on $I_n$ 
are obtained from $\widetilde{R}_{\pm}$ via the affine map from $I_n$ onto $[-1,1]$.
The right Radau polynomial $R_{+,n} \in P_{k+1}(I_n)$ is characterized by the equations
\begin{align*}
    \qty(R_{+,n}, v_h)_{I_n}
     &= 0 \quad \forall v_h \in P_{k-1}(I_n), \\
     R_{+,n}(t_{n-1}) &= 1, \\
     R_{+,n}(t_n) &= 0,
\end{align*}
for $1 \le n \le N$.
Similarly, the left Radau polynomial $R_{-,n} \in P_{k+1}(I_n)$ is characterized by
\begin{align*}
    \qty(R_{-,n}, v_h)_{I_n}
     &= 0 \quad \forall v_h \in P_{k-1}(I_n), \\
     R_{-,n}(t_{n-1}) &= 0, \\
     R_{-,n}(t_n) &= 1,
\end{align*}
for $1 \le n \le N$.
We define the higher-degree versions of the Radau polynomials
 by
\begin{align*}
R^{(\ell)}_{\pm,n}(t) &= \int_{t_{n-1}}^{t} R^{(\ell-1)}_{\pm,n}(s)\,ds,
\quad  t \in I_n,
\end{align*}
for $1 \le \ell \le k$, where $R^{(0)}_{\pm,n} := R_{\pm,n}$.

\begin{lemma}\label{lem-radau}
For $1 \le \ell \le k$ and $1\le n\le N$, we have
\begin{subequations} \label{RL-l}
\begin{align}
\qty(R^{(\ell)}_{\pm,n}, v_h)_{I_n}
 &= 0 \quad \forall v_h \in P_{k-\ell-1}(I_n),
 \label{RL-l-a}
 \\
 D^m R^{(\ell)}_{\pm,n}(t_j) &= 0,
 \quad j \in \{n-1,n\}, \, 0 \le m \le \ell-1,
 \label{RL-l-b}
 \\
 D^\ell R^{(\ell)}_{\pm,n}(t_j) &=
 R^{(0)}_{\pm,n}(t_j), \quad j \in \{n-1,n\}.
 \label{RL-l-c}
\end{align}
\end{subequations}
\end{lemma}

\begin{proof}
We first prove \eqref{RL-l-a} and $R^{(\ell)}_{\pm,n}(t_j)=0$ for $j\in\{n-1,n\}$ by induction on $\ell$.
For $\ell=0$, the relation \eqref{RL-l-a} is nothing but the
orthogonality of the Radau polynomials. Let $1\le \ell\le k$ and assume that $R^{(\ell-1)}_{\pm,n}$ is orthogonal to $P_{k-\ell}(I_n)$.
By definition, $R^{(\ell)}_{\pm,n}(t_{n-1}) = 0$. Since $1\in P_{k-\ell}(I_n)$,
the inductive hypothesis gives
\[
R^{(\ell)}_{\pm,n}(t_n) = \int_{t_{n-1}}^{t_n} R^{(\ell-1)}_{\pm,n}(s)\,ds
=\qty(R^{(\ell-1)}_{\pm,n},1)_{I_n} = 0.
\]
Let $v_h \in P_{k-\ell-1}(I_n)$ and
 take $\tilde{v}_h \in P_{k-\ell}(I_n)$ such that
 $D\tilde{v}_h = v_h$.
 Since $DR^{(\ell)}_{\pm,n} = R^{(\ell-1)}_{\pm,n}$, integration by parts yields
\begin{align*}
\qty(R^{(\ell)}_{\pm,n}, v_h)_{I_n}
&=\qty(R^{(\ell)}_{\pm,n}, D\tilde{v}_h)_{I_n} \\
&=-\qty(DR^{(\ell)}_{\pm,n}, \tilde{v}_h)_{I_n}
+ R^{(\ell)}_{\pm,n}(t_n) \tilde{v}_h(t_n)
-R^{(\ell)}_{\pm,n}(t_{n-1}) \tilde{v}_h(t_{n-1})\\
&=-\qty(R^{(\ell-1)}_{\pm,n}, \tilde{v}_h)_{I_n}
 = 0,
\end{align*}
which completes the induction.
Finally, since $D^m R^{(\ell)}_{\pm,n} = R^{(\ell-m)}_{\pm,n}$ for $0 \le m \le \ell$
and $\ell - m \ge 1$ for $0 \le m \le \ell-1$, the relations
\eqref{RL-l-b} and \eqref{RL-l-c} follow.
\end{proof}

\subsection{A TPP scheme}
Our scheme is motivated by the post-processing of the DG solution proposed in \cite{Cockburn2025}.
There, the DG solution is made continuous at the nodes by adding suitable Radau polynomials, and this post-processing is shown to result in the same discretization as the CG method.
We apply the same idea to the derivatives of the approximation.

The exact solution satisfies $D^{\ell}u(t) = D^{\ell-1}f(t,u(t))$ for $\ell\ge1$, whereas the $\ell$-th derivative
of the approximation $u_h^{(\ell-1)}$ obtained in the previous step is, in general, discontinuous at the nodes
and does not satisfy this relation there.
In the $\ell$-th step, we correct this discrepancy at both endpoints of each subinterval
by adding multiples of $R^{(\ell)}_{\pm,n}$.
By Lemma~\ref{lem-radau}, this correction does not change the derivatives of order less than $\ell$ at the nodes,
so that the continuity gained in the previous steps is preserved.

Assume that $f\in C^{k-1}(\overline{I}\times\mathbb{R})$.
Let $u_h^{(0)} = u_{\rm CG}$ be the initial approximation.
For $\ell=1,2,\ldots,k$,  we define $u_h^{(\ell)}$ recursively  by
\begin{equation}\label{tpp}
\begin{aligned}
u_h^{(\ell)}(t)
&= u_h^{(\ell-1)}(t)
+\qty
(\left. D^{\ell-1} f(t, u_h^{(\ell-1)}(t))\right|_{t=t_{n-1}}
-D^{\ell}u_h^{(\ell-1)}(t_{n-1}^+))R^{(\ell)}_{+,n}(t) \\
& \qquad
+\qty(
 \left. D^{\ell-1}f(t, u_h^{(\ell-1)}(t))\right|_{t=t_{n}}
-D^{\ell}u_h^{(\ell-1)}(t_{n}^-) )
R^{(\ell)}_{-,n}(t), \quad t \in I_n.
\end{aligned}
\end{equation}

For $0 \le m \le \ell-1$, differentiating both sides of \eqref{tpp} $m$ times and using \eqref{RL-l-b}, we have
\begin{align*}
D^mu_h^{(\ell)}(t_{n-1}^+)
&= D^m u_h^{(\ell-1)}(t_{n-1}^+), \\
D^mu_h^{(\ell)}(t_{n}^-)
&= D^m u_h^{(\ell-1)}(t_n^-),
\quad  1 \le n \le N.
\end{align*}
Hence, if $u_h^{(\ell-1)}$ belongs to $C^{\ell-1}(\overline{I})$, then  
$D^mu_h^{(\ell)}$ is continuous at the nodes for $0 \le m \le \ell-1$.
For $m = \ell$, \eqref{RL-l-c} shows that
\[
D^\ell u_h^{(\ell)}(t_j^\pm) = \left.D^{\ell-1} f(t, u_h^{(\ell-1)}(t))\right|_{t=t_{j}}, \quad  0 \le j \le N,
\]
which implies that $D^\ell u_h^{(\ell)}$ is continuous at the nodes.
By induction on $\ell$, $u_h^{(\ell)}$ belongs to $C^{\ell}(\overline{I})$.

By \eqref{RL-l}, the $\ell$-th post-processed solution is characterized by the following problem: Find $u_h^{(\ell)} \in P_{k+\ell+1}(\mathcal{I}_h) \cap C^{\ell}(\overline{I})$ such that
\begin{align}
(u_h^{(\ell)}, v_h)_{I_n}
&= (u_h^{(\ell-1)}, v_h)_{I_n}
\quad \forall v_h \in P_{k-\ell-1}(I_n),
\quad 1 \le n \le N, \label{tpp-c1}
\\
D^mu_h^{(\ell)}(t_n)
 &= D^m u_h^{(\ell-1)}(t_n),
\quad 0 \le m \le \ell-1, \,  0 \le n \le N,
\label{tpp-c2}
\\
D^{\ell} u_h^{(\ell)}(t_{n})
&=
\left.D^{\ell-1}f(t,u_h^{(\ell-1)}(t))\right|_{t=t_n},
\quad 0 \le n \le N.
\label{tpp-c3}
\end{align}
Note that \eqref{tpp-c1}
imposes no condition when $\ell = k$.
Since $P_{k-\ell-1}(I_n)\subset P_{k-\ell}(I_n)$, it follows from \eqref{tpp-c1} by induction on $\ell$ that
\begin{align} \label{tpp-c1-a}
(u_h^{(\ell)}, v_h)_{I_n} &= (u_h^{(0)}, v_h)_{I_n}
\quad \forall v_h \in P_{k-\ell-1}(I_n), \quad 1 \le n \le N.
\end{align}
By \eqref{tpp-c2} and \eqref{tpp-c3}, we have, for $0\le m\le \ell-1$,
\begin{align} \label{tpp-c2-a}
D^{\ell-m}u_h^{(\ell)}(t_{n})
= D^{\ell-m}u_h^{(\ell - m)}(t_{n})
= D^{\ell-m-1}f(t, u_h^{(\ell-m-1)}(t))\big|_{t=t_n},
\quad 0 \le n \le N.
\end{align}

In what follows, we use the shorthand notation
\[
F(t) = f(t,u(t)), \quad F^{(\ell)}_h(t) = f(t,u_h^{(\ell)}(t))
\]
and formally set $D^{-1}F = u$ and $D^{-1} F_h^{(-1)} = u_h^{(0)}$.
With this notation, \eqref{tpp-c2-a} can be rewritten as
\begin{align} \label{tpp-c2-b}
D^{\ell-m}u_h^{(\ell)}(t_n) = D^{\ell-m-1}F_h^{(\ell-m-1)}(t_n), \quad 0\le m\le\ell,
\end{align}
where the case $m=\ell$ follows from \eqref{tpp-c2}.
By \eqref{ode-a}, 
\[
 D^ju(t_n)=D^{j-1}F(t_n), \quad 0\le j\le k.
 \]

\begin{lemma} \label{lem-diff-F-Fm}
Suppose that the assumptions of Lemma~\ref{est-ucg} hold, and let $0\le m\le k-1$.
If $f \in C^{m+1}(\overline{I} \times \mathbb{R})$, then there exist positive constants $C$ and $h_0$,
independent of $n$ and $h$, such that, for $h\le h_0$,
\begin{align} \label{lem-dFm}
\qty|D^m F(t_n) - D^m F_h^{(m)} (t_n)|
\le C | u(t_n) - u_h^{(0)}(t_n)|, \quad 0 \le n \le N.
\end{align}
\end{lemma}
\begin{proof}
We proceed by induction on $m$. 
For $m=0$, \eqref{lem-dFm} follows immediately from the Lipschitz continuity of $f$.
Let $1\le m\le k-1$ and suppose that \eqref{lem-dFm} holds for $0,1,\dots,{m-1}$ in place of $m$.
We recall that $u_h^{(m)}\in C^m(\overline{I})$.
By \eqref{ode-a} and \eqref{tpp-c2-b} with $\ell=m$, we have
\[
D^ju(t_n)-D^ju_h^{(m)}(t_n)=D^{j-1}F(t_n)-D^{j-1}F_h^{(j-1)}(t_n), \quad 0\le j\le m,
\]
where, for $j=0$, the right-hand side equals $u(t_n)-u_h^{(0)}(t_n)$ by the convention above.
Hence, by the inductive hypothesis, there exist positive constants $C_1$ and $h_1$ 
independent of $n$ and $h$ such that, for $h\le h_1$,
\begin{align} \label{eq-node-err}
|D^ju(t_n)-D^ju_h^{(m)}(t_n)|\le C_1|u(t_n)-u_h^{(0)}(t_n)|, \quad 0\le j\le m, \ 0\le n\le N.
\end{align}
Since the constant $C$ in \eqref{sc} is independent of $n$, we can choose $h_0\in(0,h_1]$ such that
the right-hand side of \eqref{eq-node-err} is 
at most $1$ for $h\le h_0$ and $0\le n\le N$.
We set
\[
K=1+\max_{0\le j\le m}\|D^ju\|_{\infty,I},
\]
which is finite since $u\in H^{k+2}(I)\subset C^{k+1}(\overline{I})$ and $j \le m\le k-1$.
Clearly, $|D^ju(t_n)|\le K$ for $0\le j\le m$ and $0\le n\le N$.
By the triangle inequality, we obtain, for $h\le h_0$,
\begin{align} \label{eq-node-bound}
|D^ju_h^{(m)}(t_n)|&\le|D^ju(t_n)|+|D^ju(t_n)-D^ju_h^{(m)}(t_n)| \le K.
\end{align}

Let $w_s(t)=su(t)+(1-s)u_h^{(m)}(t)$ for $s\in[0,1]$.
We define
\[
a(t)=\int_0^1 f_x(t,w_s(t))\,ds, \quad t\in\overline{I}.
\]
Then, by the fundamental theorem of calculus, we get 
\[ 
 F(t)-F_h^{(m)}(t) = a(t)(u(t)-u_h^{(m)}(t)), \quad  t \in \overline{I}.
\]
Therefore, the Leibniz rule gives
\begin{align} \label{eq-leibniz} 
D^mF(t_n)-D^mF_h^{(m)}(t_n)
=\sum_{j=0}^m\binom{m}{j}D^{m-j}a(t_n)\qty(D^ju(t_n)-D^ju_h^{(m)}(t_n)).
\end{align} 
Note that $D^{m-j}a(t)$ is the integral over $s\in[0,1]$ of a polynomial in
$Dw_s(t),\dots,\allowbreak D^{m-j}w_s(t)$ whose coefficients are partial derivatives of $f_x$
of order at most $m-j$ evaluated at $(t,w_s(t))$.
In view of \eqref{eq-node-bound}, we have $|D^iw_s(t_n)|\le K$ for $0\le i\le m$,
and these partial derivatives are bounded on $\overline{I}\times[-K,K]$.
Consequently, $|D^{m-j}a(t_n)|$ is bounded by a constant independent of $n$ and $h$.
Combining this with \eqref{eq-node-err} and \eqref{eq-leibniz}, we obtain \eqref{lem-dFm}.
\end{proof}

\begin{lemma} \label{thm-tpp-pg}
Let $0\le\ell\le k$ and $1\le n\le N$.
The $\ell$-th post-processed solution $u_h^{(\ell)} \in P_{k+\ell+1}(\mathcal{I}_h) \cap C^{\ell}(\overline{I})$ satisfies
\begin{align} \label{tpp-ode}
\qty(D^{\ell+1} (u-u_h^{(\ell)}), v_h)_{I_n}
 &= G_\ell (v_h)
\quad \forall v_h \in P_{k}(I_n),
\end{align}
where
\begin{align}
 G_{\ell}(v_h) =  \qty(u-u_h^{(0)}, (-D)^{\ell+1} v_h)_{I_n}
 + \sum_{m=0}^\ell\intfa{D^{\ell-m-1} (F-F_h^{(\ell-m-1)}), (-D)^m v_h}.
 \label{eq-Gl}
\end{align}
\end{lemma}
 
\begin{proof}
Integrating the left-hand side of \eqref{tpp-ode} by parts $\ell + 1$ times, we have
\begin{align} \label{eq-int-by-parts}
 \qty(D^{\ell+1}(u-u_h^{(\ell)}), v_h)_{I_n}
 &=\qty(u-u_h^{(\ell)}, (-D)^{\ell+1}v_h)_{I_n}\\
 &\quad +\sum_{m=0}^{\ell}
  \intfa{D^{\ell-m}(u-u_h^{(\ell)}), (-D)^{m}v_h} \notag\\
 &=: T_1 + T_2. \notag
\end{align}
Consider the case  $\ell < k$.
Since $(-D)^{\ell+1}v_h \in P_{k- \ell - 1}(I_n)$, we can apply  \eqref{tpp-c1-a} to obtain
\[
 T_1 = \qty(u-u_h^{(0)}, (-D)^{\ell+1}v_h)_{I_n}.
\]
In the case $\ell = k$, the term $(-D)^{k+1}v_h$ vanishes, so that the above equality holds trivially.
By \eqref{tpp-c2-b} and $D^{\ell-m}u=D^{\ell-m-1}F$, we see that
\[
T_2 = \sum_{m=0}^\ell \intfa{D^{\ell-m-1}(F - F_h^{(\ell-m-1)}), (-D)^{m}v_h}.
\]
This completes the proof.
\end{proof}

\subsection{Relation to Hermite interpolation}\label{sect-hermite}
We remark that the final approximation $u_h^{(k)}$ coincides with the piecewise Hermite interpolant
obtained by applying to the CG solution the idea of Pruess \cite{Pruess1986} for linear boundary value problems.
We briefly describe the construction.
The exact solution satisfies
\[
D^m u(t)=D^{m-1}f(t,u(t)),\quad 1\le m\le k.
\]
By the chain rule, the right-hand side can be written in terms of $t$, $u(t)$, and the partial derivatives of $f$. For example,
\begin{align*}
Du(t)&=f(t,u(t)),\\
D^2u(t)&=f_t(t,u(t))+f(t,u(t))\,f_x(t,u(t)).
\end{align*}
Replacing $u(t_n)$ by $u_{\rm CG}(t_n)$ in these expressions, we obtain approximations of $D^m u(t_n)$, denoted by $q_h^{(m)}(t_n)$, for $1\le m\le k$. We also set $q_h^{(0)}(t_n)=u_{\rm CG}(t_n)$.
These approximate values determine a piecewise Hermite interpolant of degree $2k+1$.
Note that $q_h^{(m)}(t_n)=D^mu_h^{(k)}(t_n)$ for $0\le m\le k$.
Indeed, by \eqref{tpp-c2} and \eqref{tpp-c3}, we have
\[
D^mu_h^{(k)}(t_n)=D^mu_h^{(m)}(t_n)=\left.D^{m-1}f(t,u_h^{(m-1)}(t))\right|_{t=t_n},\quad 1\le m\le k.
\]
Expanding the right-hand side by the chain rule, we see by induction on $m$ that it is equal to $q_h^{(m)}(t_n)$.
Thus, the final approximation $u_h^{(k)}$ equals the Hermite interpolant determined by $q_h^{(0)}, q_h^{(1)},\ldots, q_h^{(k)}$.
\section{Error analysis}\label{sect-err}

\subsection{Auxiliary projection}
Let $0\le\ell\le k$. For $u\in C^{\ell}(\overline{I})$, we define the projection $\Pi_h^{(\ell)} u \in P_{k+\ell+1}(\mathcal{I}_h) \cap C^{\ell}(\overline{I})$ by the following conditions for $1 \le n \le N$:
\begin{align}
    \qty(\Pi_h^{(\ell)} u, v_h)_{I_n}
     &= \qty(u, v_h)_{I_n} \quad \forall v_h \in P_{k-\ell-1}(I_n),
     \label{proj-a}\\
     D^m \Pi_h^{(\ell)} u(t_j) &=  D^m u(t_j),
     \quad 0 \le m \le \ell, \ j\in\{n-1,n\}.
     \label{proj-b}
\end{align}
The projection satisfies
\begin{align}
D^{\ell+1}\Pi_h^{(\ell)}u = \mathsf{P}_k D^{\ell+1}u.
\label{proj-c}
\end{align}
To verify this, let $v_h\in P_k(I_n)$ be arbitrary, and note that $(-D)^{\ell+1}v_h\in P_{k-\ell-1}(I_n)$.
Integrating by parts $\ell+1$ times and using \eqref{proj-a} and \eqref{proj-b}, we obtain
\begin{align*}
 \qty(D^{\ell+1} u, v_h)_{I_n}
 &=\qty(u, (-D)^{\ell+1}v_h)_{I_n}
 +\sum_{m=0}^{\ell}\intfa{D^{\ell-m}u, (-D)^{m}v_h}\\
 &=\qty(\Pi_h^{(\ell)} u, (-D)^{\ell+1}v_h)_{I_n}
 +\sum_{m=0}^{\ell}\intfa{D^{\ell-m} \Pi_h^{(\ell)}u, (-D)^{m}v_h}\\
 &= \qty(D^{\ell+1}\Pi_h^{(\ell)} u, v_h)_{I_n},
\end{align*}
where the last equality follows by integrating by parts in the reverse direction.
Since $D^{\ell+1}\Pi_h^{(\ell)}u|_{I_n}$ belongs to $P_k(I_n)$, this proves \eqref{proj-c}.

 The projection has the approximation property
\begin{align*}
    \|u - \Pi_h^{(\ell)} u\|_{0,I_n} &\le Ch^{k+\ell+2}|u|_{k+\ell+2,I_n}
\end{align*}
for $1 \le n \le N$, provided that $u\in H^{k+\ell+2}(I)$.
The estimate follows from a scaling argument and the Bramble--Hilbert lemma.

\subsection{Main results}
Let $0 \le \ell \le k$.
Throughout this section, we suppose that the assumptions of Lemma~\ref{est-ucg}
and Theorem~\ref{sc-pm} are satisfied. In particular, $f\in C^{k+1}(\overline{I}\times\mathbb{R})$.
Let $e^{(\ell)} = u - u_h^{(\ell)}$ and $\Pi_h e^{(\ell)} = \Pi_h^{(\ell)} u - u_h^{(\ell)}$.
To begin with, we estimate $D^{\ell+1}\Pi_h e^{(\ell)}$ in the $L^2$-norm.

\begin{theorem} \label{highest-order-err}
There exist constants $C$ and $h_0$ such that, for $h\le h_0$,
\begin{align*}
\|D^{\ell+1} \Pi_h e^{(\ell)}\|_{0,I}
\le Ch^{k+1}\|u\|_{k+2, I}.
\end{align*}
\end{theorem}

\begin{proof}
By \eqref{proj-c}, we have
\begin{align*}
\qty(D^{\ell+1}u , v_h)_{I_n}
= \qty(D^{\ell+1} \Pi_h^{(\ell)} u, v_h)_{I_n} \quad \forall v_h\in P_k(I_n).
\end{align*} 
Let $\delta_h^{(\ell)} = D^{\ell+1} \Pi_h e^{(\ell)} \in P_k(\mathcal{I}_h)$.
By Lemma~\ref{thm-tpp-pg}, we have
\begin{align*}
G_\ell(\delta_h^{(\ell)})
&= \qty(D^{\ell+1} (u-u_h^{(\ell)}), \delta_h^{(\ell)})_{I_n} \\
&= \qty(D^{\ell+1} (\Pi_h^{(\ell)} u-u_h^{(\ell)}), \delta_h^{(\ell)})_{I_n} \\
&= \|\delta_h^{(\ell)}\|_{0, I_n}^2.
\end{align*} 

We consider the case $\ell < k$.
Noting that $D^{\ell+1}\delta_h^{(\ell)} \in P_{k-\ell-1}(\mathcal{I}_h)$, we compute \eqref{eq-Gl} with $v_h = \delta_h^{(\ell)}$ to obtain
\begin{align*}
 G_\ell(\delta_h^{(\ell)})
 &= \qty(\mathsf{P}_{k-\ell-1} (u - u_h^{(0)}), (-D)^{\ell+1}\delta_h^{(\ell)})_{I_n}\\
&\quad +\sum_{m=0}^{\ell}
\intfa{D^{\ell-m-1} (F - F_h^{(\ell-m-1)}), (-D)^{m}\delta_h^{(\ell)}}\\
&=: T_3 + T_4.
\end{align*}
First, we estimate the term $T_3$.
By the Cauchy--Schwarz inequality, we get
\[
 T_3 \le \|\mathsf{P}_{k-\ell-1} (u - u_h^{(0)})\|_{0,I_n} \|D^{\ell+1}\delta_h^{(\ell)}\|_{0,I_n}.
\]
By the inverse inequality, we have
\begin{align*}
\|D^{\ell+1}\delta_h^{(\ell)}\|_{0,I_n}
\le C h^{-\ell-1}\|\delta_h^{(\ell)}\|_{0,I_n}.
\end{align*}
Hence, we obtain
\begin{align*}
 T_3
 \le C h^{-\ell -1}\|\mathsf{P}_{k-\ell-1} (u - u_h^{(0)})\|_{0,I_n} \|\delta_h^{(\ell)}\|_{0,I_n}.
\end{align*}
Next, we turn to $T_4$. 
By Lemma~\ref{lem-diff-F-Fm} and \eqref{sc}, we have
\begin{align*}
 |D^{\ell-m-1} (F - F_h^{(\ell-m-1)})(t_{j})|
 & \le C|u(t_{j})- u_h^{(0)}(t_{j})| 
  \le C h^{2(k+1)} \|u\|_{k+2, I}
\end{align*}
and 
\begin{align*}
 |(-D)^{m}\delta_h^{(\ell)}(t_j^\pm)|
 \le Ch^{-m-1/2}\|\delta_h^{(\ell)}\|_{0,I_n}
\end{align*}
for $j = n-1,n$ and $0\le m\le\ell$, where $t_j^\pm$ stands for $t_{n-1}^+$ if $j=n-1$ and for $t_n^-$ if $j=n$.
Therefore, it follows that
\begin{align*}
 T_4
  & \le C \sum_{m=0}^{\ell} h^{2(k+1) - m -1/2} \|u\|_{k+2, I}\|\delta_h^{(\ell)}\|_{0,I_n}
  \le C h^{2(k+1) - \ell -1/2} \|u\|_{k+2, I}\|\delta_h^{(\ell)}\|_{0,I_n}.
\end{align*}
Combining these estimates, we obtain
\begin{align*}
\|\delta_h^{(\ell)}\|_{0,I_n}^2
 &= G_\ell(\delta_h^{(\ell)}) = T_3 +T_4  \\
 &\le C \qty(h^{-\ell-1}\|\mathsf{P}_{k-\ell-1} (u - u_h^{(0)})\|_{0,I_n}
 +  h^{2(k+1) - \ell -1/2}\|u\|_{k+2, I})\|\delta_h^{(\ell)}\|_{0,I_n}.
\end{align*}
In the remaining case $\ell = k$,
the term $D^{\ell+1}\delta_h^{(\ell)}$ vanishes, which yields $T_3 = 0$.
The term $T_4$ can be bounded in the same manner, and the above estimate holds
without the first term.
Dividing by $\|\delta_h^{(\ell)}\|_{0,I_n}$, squaring, summing over $n$, and using
$N\le T/(\gamma h)$ and, for $\ell<k$, Theorem~\ref{sc-pm} with $m=k-\ell-1$, we obtain
\begin{align*}
\|\delta_h^{(\ell)}\|_{0,I}^2
&\le C\qty(h^{-2\ell-2}\,h^{2(k+\ell+3)}+h^{-1}\,h^{2(2k+2-\ell)-1})\|u\|_{k+2,I}^2
\\
&= C\qty(h^{2(k+2)}+h^{2(2k+1-\ell)})\|u\|_{k+2,I}^2 .
\end{align*}
Since $2k+1-\ell\ge k+1$, the assertion follows.
\end{proof}

\begin{lemma} \label{lem-nodal-deriv}
There exist constants $C$ and $h_0$ such that, for $h\le h_0$,
\[
|D^m e^{(\ell)}(t_n)|\le Ch^{2(k+1)}\|u\|_{k+2,I},\quad 0\le m\le\ell,\ 0\le n\le N.
\]
\end{lemma}

\begin{proof}
For $m=0$, \eqref{tpp-c2} gives $e^{(\ell)}(t_n)=e^{(0)}(t_n)$. 
For $1\le m\le\ell$,
 \eqref{tpp-c2-b} gives $D^me^{(\ell)}(t_n)=D^{m-1}(F-F_h^{(m-1)})(t_n)$.
The assertion follows from Lemma~\ref{lem-diff-F-Fm} and the nodal superconvergence property \eqref{sc}.
\end{proof}

\begin{theorem} \label{pih-l2err-ell}
There exist constants $C$ and $h_0$ such that, for $h\le h_0$,
\[
 \|\Pi_h e^{(\ell)}\|_{0,I} \le C h^{k+\ell+2}\|u\|_{k+2,I}.
\]
\end{theorem}
\begin{proof}
Let $1\le n\le N$ and $t\in I_n$. 
By Taylor's theorem, we have
\[
\Pi_he^{(\ell)}(t)
=\sum_{m=0}^{\ell}\frac{1}{m!}D^m\Pi_he^{(\ell)}(t_{n-1}) (t-t_{n-1})^m
+\frac{1}{\ell!}\int_{t_{n-1}}^{t}(t-s)^{\ell}D^{\ell+1}\Pi_he^{(\ell)}(s)\,ds.
\]
By \eqref{proj-b}, we have
\[
D^m\Pi_h e^{(\ell)}(t_{n-1}) = D^m e^{(\ell)}(t_{n-1}), \quad 0\le m\le\ell.
\]
Since $|t-t_{n-1}|\le h$, Lemma~\ref{lem-nodal-deriv} and the Cauchy--Schwarz inequality yield
\[
|\Pi_he^{(\ell)}(t)|
\le C\qty(h^{2(k+1)}\|u\|_{k+2,I}
+h^{\ell+1/2}\|D^{\ell+1}\Pi_he^{(\ell)}\|_{0,I_n}).
\]

Squaring both sides and integrating over $I_n$, we obtain
\[
\|\Pi_he^{(\ell)}\|_{0,I_n}^2
\le C\qty(h^{4(k+1)+1}\|u\|_{k+2,I}^2
+h^{2(\ell+1)}\|D^{\ell+1}\Pi_he^{(\ell)}\|_{0,I_n}^2).
\]
Summing over $n$ and using $N\le T/(\gamma h)$ and Theorem~\ref{highest-order-err},
 we obtain
\[
\|\Pi_he^{(\ell)}\|_{0,I}\le C\qty(h^{2(k+1)}+h^{k+\ell+2})\|u\|_{k+2,I}.
\]

Since $\ell\le k$, the second term dominates, which proves the assertion.
\end{proof}

Combining Theorem~\ref{pih-l2err-ell} with the approximation property of $\Pi_h^{(\ell)}$, we obtain
the error estimate for the post-processed solutions.

\begin{corollary} \label{cor-err}
Let $u\in H^{k+\ell+2}(I)$. Then there exist constants $C$ and $h_0$ such that, for $h\le h_0$,
\begin{align*}
\|e^{(\ell)}\|_{0,I} &\le C h^{k+\ell+2}\|u\|_{k+\ell+2, I}.
\end{align*}
\end{corollary}
\begin{proof}
We decompose the error as $e^{(\ell)}=(u-\Pi_h^{(\ell)}u)+\Pi_he^{(\ell)}$.
By the triangle inequality, the approximation property of $\Pi_h^{(\ell)}$, and Theorem~\ref{pih-l2err-ell},
we have
\begin{align*}
\|e^{(\ell)}\|_{0,I}
&\le \|u -\Pi_h^{(\ell)} u\|_{0,I}
+ \|\Pi_h e^{(\ell)}\|_{0,I}\\
&\le Ch^{k+\ell+2}|u|_{k+\ell+2, I}
+ C h^{k+\ell+2} \|u\|_{k+2, I}.
\end{align*}
Since $\|u\|_{k+2,I}\le\|u\|_{k+\ell+2,I}$, the assertion follows.
\end{proof}

Corollary~\ref{cor-err} shows that each step of the post-processing raises the order of convergence by one.
In particular, the final approximation $u_h^{(k)}$ converges with order $2k+2$,
which is equal to the order of the nodal superconvergence.

\section{Numerical results}\label{sect-num}
In this section, we present numerical results to verify our error estimates.
We consider the problem
\[
\frac{du}{dt}(t)=u(t)^3\quad\text{for }t\in I=(0,1),\qquad u(0)=\frac{1}{2},
\]
where the exact solution is $u(t)=1/\sqrt{4-2t}$.
We use uniform partitions of $I$ into $N$ subintervals with $N = 4, 8, 16, 32$.
For $1\le k\le4$, we compute the post-processed
solutions $u_h^{(\ell)}$, $1\le\ell\le k$, defined by \eqref{tpp}.
All computations are performed in multiple-precision arithmetic, because the errors of the
higher-order approximations are below the round-off level of double-precision arithmetic.
Table~\ref{tab-err} shows the $L^2$-errors of the $\ell$-th post-processed solutions and the orders of convergence.
For all $k$ and $\ell$, we observe that the orders of convergence approach $k+\ell+2$ as $N$ increases, which agrees
with Corollary~\ref{cor-err}.
Each step of the post-processing raises the order of convergence by one, and the
final approximation $u_h^{(k)}$ converges with order $2k+2$.

\begin{table}[bhtp]
\centering
\caption{Convergence history of the $L^2$-errors of the TPP approximations}\label{tab-err}
\footnotesize
\setlength{\tabcolsep}{3.4pt}
\begin{tabular}{@{}crcccccccccc@{}}
\toprule
 & & \multicolumn{2}{c}{$\ell=0$} & \multicolumn{2}{c}{$\ell=1$} & \multicolumn{2}{c}{$\ell=2$}
 & \multicolumn{2}{c}{$\ell=3$} & \multicolumn{2}{c@{}}{$\ell=4$} \\
\cmidrule(lr){3-4}\cmidrule(lr){5-6}\cmidrule(lr){7-8}\cmidrule(lr){9-10}\cmidrule(lr){11-12}
$k$ & $N$ & Error & Order & Error & Order & Error & Order & Error & Order & Error & Order \\
\midrule
       1 &        4 & 4.65e$-$05 &       -- & 1.04e$-$05 &       -- \\
         &        8 & 5.97e$-$06 &     2.96 & 6.79e$-$07 &     3.93 \\
         &       16 & 7.52e$-$07 &     2.99 & 4.30e$-$08 &     3.98 \\
         &       32 & 9.42e$-$08 &     3.00 & 2.69e$-$09 &     4.00 \\
\midrule
       2 &        4 & 1.98e$-$06 &       -- & 2.91e$-$07 &       -- & 8.87e$-$08 &       -- \\
         &        8 & 1.30e$-$07 &     3.93 & 9.80e$-$09 &     4.89 & 1.54e$-$09 &     5.85 \\
         &       16 & 8.26e$-$09 &     3.98 & 3.13e$-$10 &     4.97 & 2.47e$-$11 &     5.96 \\
         &       32 & 5.18e$-$10 &     3.99 & 9.83e$-$12 &     4.99 & 3.90e$-$13 &     5.99 \\
\midrule
       3 &        4 & 9.26e$-$08 &       -- & 1.20e$-$08 &       -- & 2.34e$-$09 &       -- & 8.86e$-$10 &       -- \\
         &        8 & 3.13e$-$09 &     4.89 & 2.08e$-$10 &     5.84 & 2.10e$-$11 &     6.80 & 4.12e$-$12 &     7.75 \\
         &       16 & 9.99e$-$11 &     4.97 & 3.36e$-$12 &     5.96 & 1.71e$-$13 &     6.94 & 1.70e$-$14 &     7.92 \\
         &       32 & 3.14e$-$12 &     4.99 & 5.29e$-$14 &     5.99 & 1.35e$-$15 &     6.98 & 6.72e$-$17 &     7.98 \\
\midrule
       4 &        4 & 4.53e$-$09 &       -- & 5.48e$-$10 &       -- & 9.05e$-$11 &       -- & 2.12e$-$11 &       -- & 9.34e$-$12 &       -- \\
         &        8 & 7.90e$-$11 &     5.84 & 4.95e$-$12 &     6.79 & 4.23e$-$13 &     7.74 & 5.16e$-$14 &     8.69 & 1.18e$-$14 &     9.63 \\
         &       16 & 1.27e$-$12 &     5.95 & 4.03e$-$14 &     6.94 & 1.74e$-$15 &     7.92 & 1.08e$-$16 &     8.90 & 1.25e$-$17 &     9.88 \\
         &       32 & 2.01e$-$14 &     5.99 & 3.19e$-$16 &     6.98 & 6.91e$-$18 &     7.98 & 2.14e$-$19 &     8.97 & 1.25e$-$20 &     9.97 \\
\bottomrule
\end{tabular}
\end{table}

Next, we verify the superconvergence properties of the CG solution stated in \eqref{sc} and Theorem~\ref{sc-pm}.
Table~\ref{tab-nodal} shows the maximum nodal error of the CG solution, i.e., $\max_{0\le n\le N}|u(t_n)-u_{\rm CG}(t_n)|$. Table~\ref{tab-proj} displays the $L^2$-norms of
the projected errors $\mathsf{P}_m(u-u_{\rm CG})$ for $0\le m\le k$.
We observe that the orders of convergence approach $2k+2$ at the nodes and $2k+2-m$ for the projected errors,
which are in full agreement with \eqref{sc} and Theorem~\ref{sc-pm}.
\begin{table}[bhtp]
\centering
\caption{Convergence history of the maximum nodal error of the CG solution}\label{tab-nodal}
\footnotesize
\setlength{\tabcolsep}{3.4pt}
\begin{tabular}{@{}rcccccccc@{}}
\toprule
 & \multicolumn{2}{c}{$k=1$} & \multicolumn{2}{c}{$k=2$} & \multicolumn{2}{c}{$k=3$} & \multicolumn{2}{c}{$k=4$} \\
\cmidrule(lr){2-3}\cmidrule(lr){4-5}\cmidrule(lr){6-7}\cmidrule(lr){8-9}
$N$ & Error & Order & Error & Order & Error & Order & Error & Order \\
\midrule
4 & 1.54e$-$06 & -- & 7.63e$-$10 & -- & 8.75e$-$13 & -- & 1.37e$-$15 & -- \\
8 & 9.78e$-$08 & 3.98 & 1.25e$-$11 & 5.93 & 3.77e$-$15 & 7.86 & 1.57e$-$18 & 9.77 \\
16 & 6.14e$-$09 & 3.99 & 1.98e$-$13 & 5.98 & 1.51e$-$17 & 7.96 & 1.60e$-$21 & 9.94 \\
32 & 3.84e$-$10 & 4.00 & 3.11e$-$15 & 6.00 & 5.95e$-$20 & 7.99 & 1.58e$-$24 & 9.98 \\
\bottomrule
\end{tabular}
\end{table}

\begin{table}[bhtp]
\centering
\caption{Convergence history of the projected errors $\|\mathsf{P}_m(u-u_{\rm CG})\|_{0,I}$}\label{tab-proj}
\footnotesize
\setlength{\tabcolsep}{3.4pt}
\begin{tabular}{@{}crcccccccccc@{}}
\toprule
 & & \multicolumn{2}{c}{$m=0$} & \multicolumn{2}{c}{$m=1$} & \multicolumn{2}{c}{$m=2$} & \multicolumn{2}{c}{$m=3$} & \multicolumn{2}{c}{$m=4$} \\
\cmidrule(lr){3-4}\cmidrule(lr){5-6}\cmidrule(lr){7-8}\cmidrule(lr){9-10}\cmidrule(lr){11-12}
$k$ & $N$ & Error & Order & Error & Order & Error & Order & Error & Order & Error & Order \\
\midrule
1 & 4 & 4.07e$-$06 & -- & 3.89e$-$05 & -- \\
 & 8 & 2.66e$-$07 & 3.94 & 5.00e$-$06 & 2.96 \\
 & 16 & 1.68e$-$08 & 3.98 & 6.29e$-$07 & 2.99 \\
 & 32 & 1.05e$-$09 & 4.00 & 7.88e$-$08 & 3.00 \\
\midrule
2 & 4 & 2.31e$-$09 & -- & 6.66e$-$08 & -- & 1.59e$-$06 & -- \\
 & 8 & 4.00e$-$11 & 5.85 & 2.24e$-$09 & 4.89 & 1.04e$-$07 & 3.93 \\
 & 16 & 6.44e$-$13 & 5.96 & 7.16e$-$11 & 4.97 & 6.62e$-$09 & 3.98 \\
 & 32 & 1.01e$-$14 & 5.99 & 2.25e$-$12 & 4.99 & 4.15e$-$10 & 3.99 \\
\midrule
3 & 4 & 2.95e$-$12 & -- & 8.55e$-$11 & -- & 2.01e$-$09 & -- & 7.24e$-$08 & -- \\
 & 8 & 1.37e$-$14 & 7.75 & 7.71e$-$13 & 6.79 & 3.49e$-$11 & 5.84 & 2.45e$-$09 & 4.89 \\
 & 16 & 5.66e$-$17 & 7.92 & 6.29e$-$15 & 6.94 & 5.63e$-$13 & 5.96 & 7.81e$-$11 & 4.97 \\
 & 32 & 2.24e$-$19 & 7.98 & 4.97e$-$17 & 6.98 & 8.87e$-$15 & 5.99 & 2.45e$-$12 & 4.99 \\
\midrule
4 & 4 & 4.98e$-$15 & -- & 1.45e$-$13 & -- & 3.39e$-$12 & -- & 7.25e$-$11 & -- & 3.48e$-$09 & -- \\
 & 8 & 6.32e$-$18 & 9.62 & 3.56e$-$16 & 8.67 & 1.59e$-$14 & 7.73 & 6.55e$-$13 & 6.79 & 6.07e$-$11 & 5.84 \\
 & 16 & 6.69e$-$21 & 9.88 & 7.44e$-$19 & 8.90 & 6.56e$-$17 & 7.92 & 5.33e$-$15 & 6.94 & 9.79e$-$13 & 5.95 \\
 & 32 & 6.68e$-$24 & 9.97 & 1.48e$-$21 & 8.97 & 2.60e$-$19 & 7.98 & 4.21e$-$17 & 6.98 & 1.54e$-$14 & 5.99 \\
\bottomrule
\end{tabular}
\end{table}

\section*{Acknowledgments}
We would like to thank Professor Bernardo Cockburn of the University of Minnesota
for introducing us to this research topic and for generously sharing his knowledge and insights.

\bibliographystyle{siamplain-nodoi}
\bibliography{tpp}

\end{document}